\documentclass[12pt]{amsart}
\usepackage[margin=1.1in]{geometry}
\usepackage{amssymb,mathtools}
\usepackage{booktabs}
\usepackage[hidelinks]{hyperref}
\hypersetup{pdftitle={Long non-transitive cycles of dice},pdfauthor={Vadim Genkin}}
\usepackage{xurl}

\newcommand{\doilink}[1]{\href{https://doi.org/#1}{\nolinkurl{doi:#1}}}
\newcommand{\arxiv}[1]{\href{https://arxiv.org/abs/#1}{arXiv:#1}}
\newcommand{\Zone}{10.5281/zenodo.24399249}
\newcommand{\Ztwo}{10.5281/zenodo.24413311}
\newcommand{\ZtwoV}{10.5281/zenodo.24588418}
\newcommand{\zdoi}[1]{\href{https://doi.org/10.5281/zenodo.#1}{\texttt{doi:}\allowbreak\texttt{10.5281/}\allowbreak\mbox{\texttt{zenodo.#1}}}}
\newtheorem{theorem}{Theorem}[section]
\newtheorem{lemma}[theorem]{Lemma}
\newtheorem{proposition}[theorem]{Proposition}
\newtheorem{corollary}[theorem]{Corollary}
\newtheorem{conjecture}[theorem]{Conjecture}
\newtheorem*{conjecture*}{Conjecture}
\newtheorem*{claim*}{Claim}
\theoremstyle{definition}
\newtheorem{definition}[theorem]{Definition}
\newtheorem{problem}[theorem]{Problem}
\theoremstyle{remark}
\newtheorem{remark}[theorem]{Remark}

\newcommand{\Z}{\mathbb{Z}}
\newcommand{\hd}[1]{\begin{tabular}[b]{@{}c@{}}#1\end{tabular}}
\newcommand{\eps}{\varepsilon}
\newcommand{\PC}{\operatorname{PC}}
\newcommand{\FC}{\operatorname{FC}}

\title{Long non-transitive cycles of dice}
\author{Vadim Genkin}
\address{Independent researcher, Tallinn, Estonia}
\email{vadim.genkin@gmail.com}
\thanks{ORCID: 0009-0006-6354-3821. This paper combines and supersedes two preprints of the author, \zdoi{24399249} and \zdoi{24413311}, including the addenda in versions~2 and~3 of the latter, \zdoi{24588418} (a flagged cycle in the neutral graph $H_{14}$, Proposition~\ref{prop:H}, which improves the growth constant) and \zdoi{24827088} (Theorem~\ref{thm:few}). The case $n=12$ of Theorem~\ref{thm:exact} is the main result of the author's note \zdoi{24921918}. The certificates and programs used here are supplementary files of the two preprints, of version~2 of the second one and of the note, except for two short programs supplied with this article.}
\date{December 2026}

\begin{document}

\begin{abstract}
Consider, for $n\ge3$, dice with $n$ faces whose face values lie in $\{1,\dots,n\}$, and let $G_n$ be the directed graph on these dice in which $X\to Y$ if $X$ beats $Y$ in exactly $\lfloor n^2/2\rfloor+1$ of the $n^2$ pairs of faces, the smallest possible advantage above one half. Easlick conjectured that $n=6$ is the largest $n$ for which the longest directed cycle of $G_n$ has length exactly $n$; this was proved in a Lean~4 formalisation by the Omega Institute on 30 October 2026, the day after the conjecture appeared, and again by Levinstein on 25 November 2026, with the part for $n\ge7$ formalised in Lean. We show that for every $n\ge7$ the graph $G_n$ contains directed cycles of every length from $3$ to $(15n-67)/2$. We determine the length $c(n)$ of the longest cycles for $7\le n\le12$: it is $797$, $3482$, $18\,893$, $77\,403$, $319\,115$ and $1\,255\,103$, and in each case it equals the largest number of dice that can be covered by vertex-disjoint cycles. The upper bounds are certified by integral dual solutions of the assignment linear program. Moreover, $c(n)\ge 19195962^{\lfloor (n-7)/14\rfloor}$ for $n\ge35$, so that $\liminf_{n}\frac1n\log_2c(n)>1.728$, while trivially $c(n)<4^n$. The constructions embed direct products of smaller graphs $G_a$, and of neutral graphs (whose arcs join dice that win exactly half of the pairs of faces), into $G_n$, and combine them with a detour lemma, computer-verified seed cycles and a phase-shifted product of cycles whose lengths are not coprime. Finally, every cycle uses at least five distinct face values, and five suffice exactly when $n=7$ or $n\ge9$. Version~2 summarises recent unrefereed work by others: Uyar reports Lean-formalised proofs that $c(n)/\binom{2n-1}{n}\to1$, and littlenoob-cccp reports that $G_n$ has cycles of every length from $3$ to $c(n)$ for $7\le n\le13$, with $c(13)=4\,969\,949$; for $n\le12$ we confirm this independently.
\end{abstract}

\maketitle

\section{Introduction}

Non-transitive dice have been a source of pleasant surprises at least since Gardner's column on Efron's dice~\cite{Gardner}; see \cite{Savage,CGGLM,SS,Grime,BGH} for later work. Recently Easlick~\cite{Easlick} studied dice with $n$ faces whose face values are taken, with repetitions allowed, from $[n]=\{1,\dots,n\}$, and asked for non-transitive cycles in which every die beats the next one with the same and smallest possible advantage.

We identify a die with the multiset $X=\{x_1\le\dots\le x_n\}$ of its face values, so there are $\binom{2n-1}{n}$ dice, and put
\[
  w(X,Y)=\#\{(i,j)\in[n]^2 : x_i>y_j\},\qquad \Pr(X\text{ beats }Y)=w(X,Y)/n^2 .
\]
For $n\ge3$, the least attainable value of $\Pr(X\text{ beats }Y)$ exceeding $1/2$ is $W_n/n^2$, where
\begin{equation}\label{eq:Wn}
  W_n=\lfloor n^2/2\rfloor+1=\tfrac{n^2}{2}+\delta_n,\qquad
  \delta_n=\begin{cases}1,& n\text{ even},\\ \tfrac12,& n\text{ odd},\end{cases}
\end{equation}
see \cite[(1) of version~2]{Easlick}. Following~\cite{Easlick}, let $G_n$ be the digraph whose vertices are the dice with faces in $[n]$, with an arc $X\to Y$ if and only if $w(X,Y)=W_n$. A non-transitive cycle of length $k$ with uniform and minimal winning advantage in the sense of~\cite{Easlick} is exactly a directed cycle of length $k$ in $G_n$. All cycles in this paper are directed and have pairwise distinct vertices. We write $c(n)$ for the \emph{circumference} of $G_n$, the length of a longest cycle, with $c(n)=0$ if $G_n$ is acyclic. Trivially,
\[
  c(n)\;\le\;|V(G_n)|\;=\;\binom{2n-1}{n}\;=\;\frac12\binom{2n}{n}\;<\;4^n .
\]

Easlick showed by an exhaustive computation that $G_3$, $G_4$ and $G_5$ are acyclic and that $c(6)=6$; in fact $G_6$ has exactly two cycles of length~$6$. He also found cycles of lengths $14$, $29$, $10$ and $110$ in $G_7,\dots,G_{10}$ (in the first version of~\cite{Easlick}; versions~2 and~3 list cycles of length $n+1$ in $G_n$ for $7\le n\le12$ instead), and made the following conjecture.

\begin{conjecture*}[Easlick {\cite[Conjecture~1]{Easlick}}]
$n=6$ is the largest $n\ge 3$ such that the set of non-standard $n$-sided dice admits a non-transitive cycle of maximum length $n$ with uniform and minimal winning advantage.
\end{conjecture*}

As in the proof of \cite[Theorem~1 of version~2, Theorem~4 of version~3]{Easlick}, we read this as the statement that $c(n)\ne n$ for every $n\ge7$. Callens~\cite{Callens} rechecked Easlick's computations independently and found cycles of every length from $3$ to $28$ in $G_7$. The conjecture was proved on 30 October 2026, one day after it appeared, in the \texttt{trureturing} project of the Omega Institute~\cite{Omega}, where the proof is formalised in Lean~4. There a padding construction turns a cycle of even length $k$ in $G_r$ into one of length $k(t+1)$ in $G_{r+2t}$ for every $t\ge3$; this gives cycles of length $3n-12$ in $G_n$ for even $n\ge12$ and of length $7n-35$ for odd $n\ge13$, and explicit cycles cover $7\le n\le11$. On 25 November 2026 Levinstein~\cite{Levinstein} gave another proof, whose part for $n\ge7$ is formalised in Lean~4, with explicit cycles of length $3(n-7)$ in $G_n$ for odd $n\ge11$, of length $3(n-10)$ for even $n\ge16$ and of length $n+1$ for $n\in\{7,8,9,10,12,14\}$. How long the longest cycles are, and which lengths occur, was left open.

\medskip\noindent\textbf{Results.}

\begin{theorem}[Every length up to a linear bound]\label{thm:A}
For every $n\ge7$ and every integer $\ell$ with $3\le\ell\le\frac{15n-67}{2}$, the graph $G_n$ contains a cycle of length~$\ell$. In particular, $G_n$ contains cycles of lengths $n$ and $n+1$.
\end{theorem}

Theorem~\ref{thm:A}, which first appeared in~\cite{Genkin1}, gives $c(n)\ge n+1$ for all $n\ge7$, and so another short proof of Easlick's conjecture. It also concerns the alternative reading of the conjecture, that $G_n$ has no cycle of length exactly $n$ for $n\ge7$: this fails for every $n\ge7$, not only for $n=7$ as observed in~\cite{Callens}. Consequently $n=6$ is the only $n$ for which $G_n$ has a cycle of length $n$ that is also a longest cycle.

Our second result determines $c(n)$ for the next six values of $n$. A \emph{cycle packing} of a digraph is a set of vertex-disjoint cycles, and we write $\nu(G_n)$ for the largest number of vertices of $G_n$ covered by a cycle packing. Clearly $c(n)\le\nu(G_n)$.

\begin{theorem}[Exact circumferences]\label{thm:exact}
$c(7)=797$, $c(8)=3482$, $c(9)=18\,893$, $c(10)=77\,403$, $c(11)=319\,115$ and $c(12)=1\,255\,103$. Moreover, $c(n)=\nu(G_n)$ for $7\le n\le12$.
\end{theorem}

The proof is computer-assisted but fully certified: for each $n$ we exhibit a cycle of the stated length and a pair of integer vectors $(u,v)$ which, by a two-line duality argument (Lemma~\ref{lem:dual}), proves that no family of disjoint cycles covers more dice. For $n\le11$ both certificates are checked by a short independent program. The case $n=12$ is the main result of the separate note~\cite{Genkin3}, where the certificates are checked by two independently written programs; the note also shows that $G_{12}$ has exactly $26\,467\,611\,063$ arcs, a count that is also proved in Lean~4. The values grow fast: $c(n)/\binom{2n-1}{n}$ equals $0.464$, $0.541$, $0.777$, $0.838$, $0.905$ and $0.928$ for $n=7,\dots,12$. For these $n$ the graph $G_n$ also contains a cycle of every length from $3$ to $c(n)$. This was first shown by littlenoob-cccp~\cite{LN}, from the cycles in our certificates; Remark~\ref{rem:pancyc} confirms it with a different certificate.

For the growth rate, the key ingredient is a family of \emph{neutral} graphs. For even $a$ let $H_a$ be the digraph on the dice with $a$ faces in $[a]$, with an arc $Y\to Y'$ whenever $w(Y,Y')=a^2/2$. Stacking a die of $H_a$ above a die of $G_m$ does not change the excess $w(X,X')-m^2/2$ of an arc $X\to X'$ of $G_m$ (Lemma~\ref{lem:neutral}), so a cycle of $H_a$ can be multiplied into any cycle of $G_m$ at the cost of $a$ faces and no further room. Repeated multiplication by the same cycle needs a way around the fact that the lengths are no longer coprime. A \emph{phase-shifted} product (Lemma~\ref{lem:phase}) does this, using a cycle of length~$3$ that meets the neutral cycle in one vertex (a ``flag'') to shift the phase.

\begin{theorem}[Growth from neutral cycles]\label{thm:growth}
Let $a\ge2$ be even, and suppose that $H_a$ contains a cycle $Q$ of prime length $h\ge5$ and a cycle of length $3$ that meets $Q$ in exactly one vertex. Then
\[
  c(n)\ \ge\ (h-1)^{\lfloor (n-7)/a\rfloor}\qquad\text{for all } n\ge 2a+7.
\]
\end{theorem}

A cycle together with a cycle of length $3$ that meets it in exactly one vertex is called a \emph{flagged cycle} (Definition~\ref{def:flag}). The neutral graph $H_{10}$ has $92\,378$ vertices, and we find that its circumference is exactly $83\,072$; it contains a flagged cycle of prime length $83\,071$. A sparsified search in $H_{12}$, which has $1\,352\,078$ vertices, finds a flagged cycle of prime length $1\,261\,177$, and a randomised local search in $H_{14}$, which has $20\,058\,300$ vertices, finds a flagged cycle of prime length $19\,195\,963$, through $95.7\%$ of its vertices (Proposition~\ref{prop:H}). Hence:

\begin{corollary}\label{cor:rate}
For all $n\ge27$ we have $c(n)\ge 83070^{\lfloor (n-7)/10\rfloor}$, for all $n\ge31$ we have $c(n)\ge 1261176^{\lfloor (n-7)/12\rfloor}$, and for all $n\ge35$ we have $c(n)\ge 19195962^{\lfloor (n-7)/14\rfloor}$. Consequently
\[
  \liminf_{n\to\infty}\frac{\log_2 c(n)}{n}\ \ge\ \frac{\log_2 19195962}{14}\ =\ 1.72816\ldots
\]
\end{corollary}

Together with the trivial bound $c(n)<4^n$, this shows that $1.728<\frac1n\log_2c(n)<2$ for all large $n$; in particular, the longest cycles have $4^{\Theta(n)}$ vertices. The argument is general: any good enough flagged cycle in any $H_a$ gives a better constant. The data (Table~\ref{tab:H}) indicate that the circumference of $H_a$ is a fraction of $|V(H_a)|$ that tends to~$1$, and in all computed cases there are flagged cycles of prime length almost as long. If flagged cycles of prime length $4^{(1-o(1))a}$ exist in $H_a$, then $\lim_{n\to\infty}\frac1n\log_2c(n)=2$.

Several of the questions stated in the first version of this paper, all of which go back to the preprints~\cite{Genkin1,Genkin2}, have been addressed in work by others that has not yet been refereed. In two preprints of 15 December 2026, Uyar~\cite{Uyar1,Uyar2} reports proofs, formalised in Lean~4, that $\lim_{n\to\infty}\frac1n\log_2c(n)=2$ and even $c(n)/\binom{2n-1}{n}\to1$; both preprints state that independent human peer review is pending. Further claims, by littlenoob-cccp~\cite{LN} and by Eucaristo~\cite{Eucaristo1,Eucaristo2}, concern $n=13$, long intervals of cycle lengths and flagged cycles in neutral graphs. Section~\ref{sec:open} states the open problems and conjectures and summarises these claims.

Our last result concerns the face values themselves. Win counts depend only on the relative order of the face values, so a cycle whose dice together use $r$ distinct values can be relabelled into a cycle of dice with all faces in $[r]$. For $n\ge6$ the graph $G_n$ has cycles (by~\cite{Easlick} and Theorem~\ref{thm:A}), and we let $v(n)$ be the least number of distinct face values used by the dice of a cycle of $G_n$. Versions~2 and~3 of Easlick's preprint~\cite[Sections~3 and~5, respectively, and Table~1]{Easlick} already searched among dice with faces in $[5]$ or $[6]$; for instance, they list a cycle of length~$12$ in $G_{11}$ whose dice use only the values $1,\dots,5$. The first preprint~\cite[Remark~8.2 and Problem~9.4]{Genkin1} found by computation that no cycle uses at most $4$ values for $n\le25$, that cycles using $5$ values exist for $n=7$ and $9\le n\le25$ but not for $n=8$, and asked whether every cycle of every $G_n$ uses at least $5$ values. The answer is yes, and five values suffice for every $n\ge7$ except $n=8$.

\begin{theorem}[Few face values]\label{thm:few}
Every cycle of $G_n$ uses at least $5$ distinct face values. Moreover, $v(n)=5$ for $n=7$ and for every $n\ge9$, while $v(6)=v(8)=6$. For every $n\ge6$ the minimum $v(n)$ is attained by a cycle of length~$3$.
\end{theorem}

The lower bound comes from the number of faces at least~$3$: if $X\to Y\to Z$ in $G_n$ and the three dice have faces in $[4]$, then $Z$ has fewer such faces than~$X$ (Lemma~\ref{lem:four}). The upper bound for $n=7$ and $n\ge9$ comes from two explicit families of cycles of length~$3$, together with one more cycle for $n=10$ (Lemma~\ref{lem:five}); the values $v(6)=v(8)=6$ rest on two small computations.

The first of the two preprints that this paper combines~\cite{Genkin1} also proved weaker exponential lower bounds: $c(n)\ge2^{(n+4)/5}$ for $n\ge7$, by repeatedly squaring flagged cycles with Lemmas~\ref{lem:prod}(a) and~\ref{lem:detour}, and $c(n)\ge2^{(2n-55)/9}$ for $n\ge7$ and $\liminf_{n}\frac1n\log_2c(n)\ge\frac14$, by a construction driven by the reflected binary Gray code~\cite{Gray}, \cite[Section~7.2.1.1]{Knuth}. For every $n\ge7$ these bounds are weaker than those of Theorem~\ref{thm:A} and Corollary~\ref{cor:rate}, and we omit them.

\medskip\noindent\textbf{Outline.}
All constructions rest on a simple bookkeeping identity for dice whose faces are split into blocks lying in disjoint intervals (Lemma~\ref{lem:blocks}). It yields three embeddings:
\begin{itemize}
  \item the \emph{lift} $X\mapsto X\uplus\{n+1\}$ embeds $G_n$ into $G_{n+1}$ when $n$ is even (Lemma~\ref{lem:lift});
  \item the \emph{stacking} $(X,Y)\mapsto X\uplus(Y+a)$ embeds the direct product $G_a\times G_b$ into $G_{a+b}$ when $a$ and $b$ are odd (Lemma~\ref{lem:stack});
  \item the same kind of stacking embeds $G_m\times H_a$ into $G_{m+a}$ for every $m$ when $a$ is even (Lemma~\ref{lem:neutral}).
\end{itemize}
Cycles in direct products combine multiplicatively when their lengths are coprime, but products of cycles alone only produce lengths dividing a fixed integer. Flexible lengths come from a \emph{detour} lemma (Lemma~\ref{lem:detour}), which grafts a short cycle onto a long one and uses a fixed ``gadget'' in $G_7$ to keep the result a cycle. Together with finitely many computer-verified seeds (Section~\ref{sec:seeds}) this proves Theorem~\ref{thm:A} (Section~\ref{sec:A}). Theorem~\ref{thm:exact} is proved in Section~\ref{sec:exact} by means of cycle packings and linear programming duality, Theorem~\ref{thm:growth} and Corollary~\ref{cor:rate} in Section~\ref{sec:growth} by means of the phase-shifted product, and Theorem~\ref{thm:few} in Section~\ref{sec:few}. Section~\ref{sec:data} records further data on the neutral graphs, Section~\ref{sec:comp} describes the computations and how to check them, and Section~\ref{sec:open} lists open problems and conjectures, together with recent work on them by others.

Every computer-assisted step in the proofs of Theorems~\ref{thm:A} and~\ref{thm:exact} and of Propositions~\ref{prop:seeds} and~\ref{prop:H} comes with a certificate, which is checked by verification programs separate from the search programs. The chords behind Remark~\ref{rem:pancyc} are the exception: one program finds them and then checks each of them directly. The other computational data (Tables~\ref{tab:stats} and~\ref{tab:H} and Remark~\ref{rem:G7}) and the two small computations for $n=6$ and $n=8$ in the proof of Theorem~\ref{thm:few} can be recomputed with the programs provided. The certificates and programs are the supplementary files of the two preprints~\cite{Genkin1,Genkin2} and, for $n=12$, of the note~\cite{Genkin3}, except for two short programs, which check Section~\ref{sec:few} and Remark~\ref{rem:pancyc} and are supplementary material of this article.

\section{Blocks, lifts and stacking}\label{sec:blocks}

For finite multisets $X,Y$ of integers put $w(X,Y)=\#\{(x,y)\in X\times Y: x>y\}$, counted with multiplicity. If $|X|=|Y|=m$, we call
\[
  \eps(X,Y)=w(X,Y)-\frac{m^2}{2}
\]
the \emph{excess} of $X$ over $Y$. Thus $X\to Y$ is an arc of $G_n$ if and only if $X$ and $Y$ are dice with faces in $[n]$ and $\eps(X,Y)=\delta_n$. We write $X+s=\{x+s:x\in X\}$ and write $X\uplus Y$ for the union of multisets, in which multiplicities add. For $n\le9$ we write dice as strings of digits, for instance $\mathtt{1333556}=\{1,3,3,3,5,5,6\}$.

Since $w(X,Y)+w(Y,X)\le n^2<2W_n$ and $w(X,X)\le (n^2-n)/2<W_n$, the digraph $G_n$ has no loops and no cycles of length $2$.

\begin{lemma}[Block identity]\label{lem:blocks}
Let $I_1<I_2<\dots<I_r$ be intervals of integers, meaning that every element of $I_i$ is smaller than every element of $I_{i+1}$, and let $X=X_1\uplus\dots\uplus X_r$ and $Y=Y_1\uplus\dots\uplus Y_r$ with $X_i,Y_i\subseteq I_i$ and $|X_i|=|Y_i|$ for all $i$. Then
\[
  \eps(X,Y)=\sum_{i=1}^r\eps(X_i,Y_i).
\]
\end{lemma}

\begin{proof}
Let $a_i=|X_i|$ and $N=\sum_i a_i$. A pair $(x,y)$ with $x\in X_i$ and $y\in Y_j$ is a win if and only if $i>j$, or $i=j$ and $x>y$. Hence $w(X,Y)=\sum_i w(X_i,Y_i)+\sum_{i>j}a_ia_j$, and the claim follows from $N^2/2=\sum_i a_i^2/2+\sum_{i>j}a_ia_j$.
\end{proof}

\begin{lemma}\label{lem:basic}
\leavevmode
\begin{enumerate}
\item[(a)] If each value $v$ occurs exactly $q_v$ times in $B$, then $\eps(B,B)=-\frac12\sum_v q_v^2$.
\item[(b)] For integers $x$ and $x'$ we have $\eps(\{x\},\{x'\})=[x>x']-\frac12$, where $[P]=1$ if $P$ holds and $[P]=0$ otherwise.
\end{enumerate}
\end{lemma}

\begin{proof}
(a) Among the $|B|^2$ ordered pairs of elements of $B$ exactly $\sum_v q_v^2$ are ties, and the others split evenly into wins and losses.
Part (b) is clear.
\end{proof}

For even $a\ge2$, the \emph{neutral graph} $H_a$ is the digraph whose vertices are the dice with $a$ faces in $[a]$, with an arc $Y\to Y'$ if and only if $w(Y,Y')=a^2/2$, that is, $\eps(Y,Y')=0$. By Lemma~\ref{lem:basic}(a), $\eps(Y,Y)<0$, so $H_a$ has no loops. Unlike $G_n$, the graph $H_a$ may contain cycles of length $2$; this does no harm below.

By~\eqref{eq:Wn}, an arc $X_i\to Y_i$ of $G_{a_i}$ contributes $\delta_{a_i}$ to the sum in Lemma~\ref{lem:blocks}, an arc of $H_{a_i}$ contributes $0$, and a block consisting of a single fixed face contributes $-\frac12$ by Lemma~\ref{lem:basic}(b). The combined pair is an arc of $G_N$ exactly when the contributions add up to $\delta_N$. The three cases we need are $\delta_n-\frac12=\delta_{n+1}$ for even $n$, $\delta_a+\delta_b=\delta_{a+b}$ for odd $a$ and $b$, and $\delta_m+0=\delta_{m+a}$ for even $a$.

\begin{lemma}[Lift]\label{lem:lift}
Let $n$ be even. The map $\lambda(X)=X\uplus\{n+1\}$ is injective and maps arcs of $G_n$ to arcs of $G_{n+1}$.
\end{lemma}

\begin{proof}
Apply Lemma~\ref{lem:blocks} with the blocks $X$ and $\{n+1\}$: the excess is $1-\frac12=\delta_{n+1}$.
\end{proof}

This lemma first appeared in~\cite{Genkin1}; it is also Theorem~1 of the third version of~\cite{Easlick}.

For a multiset $X$ of size $m$ and a multiset $Y$ we put $\sigma(X,Y)=X\uplus(Y+m)$.

\begin{lemma}[Stacking]\label{lem:stack}
Let $a$ and $b$ be odd. The map $\sigma$ from $V(G_a)\times V(G_b)$ to $V(G_{a+b})$ is injective, and if $X\to X'$ in $G_a$ and $Y\to Y'$ in $G_b$, then $\sigma(X,Y)\to\sigma(X',Y')$ in $G_{a+b}$. Thus $\sigma$ embeds the direct product $G_a\times G_b$ as a subgraph of $G_{a+b}$.
\end{lemma}

\begin{proof}
The faces of $\sigma(X,Y)=X\uplus(Y+a)$ lie in $[a+b]$, and $X$ and $Y$ are recovered as the faces $\le a$ and $>a$. For arcs, Lemma~\ref{lem:blocks} with blocks in $[1,a]$ and $[a+1,a+b]$ gives the excess $\frac12+\frac12=1=\delta_{a+b}$.
\end{proof}

\begin{lemma}[Neutral stacking]\label{lem:neutral}
Let $m\ge1$ and let $a$ be even. The map $\sigma$ from $V(G_m)\times V(H_a)$ to $V(G_{m+a})$ is injective, and if $X\to X'$ in $G_m$ and $Y\to Y'$ in $H_a$, then $\sigma(X,Y)\to\sigma(X',Y')$ in $G_{m+a}$.
\end{lemma}

\begin{proof}
The faces of $X$ and $X'$ lie in $[m]$ and those of $Y+m$ and $Y'+m$ in $[m+1,m+a]$, so both dice have $m+a$ faces in $[m+a]$. By Lemma~\ref{lem:blocks},
$\eps(\sigma(X,Y),\sigma(X',Y'))=\eps(X,X')+\eps(Y,Y')=\delta_m+0=\delta_{m+a}$, since $m$ and $m+a$ have the same parity. Finally, $X$ consists of the faces of $\sigma(X,Y)$ that are at most $m$, and $Y$ is recovered from the others.
\end{proof}

\begin{remark}\label{rem:parity}
Parity is essential in Lemmas~\ref{lem:lift} and~\ref{lem:stack}. Stacking arcs of $G_a$ and $G_b$ for $a$ and $b$ not both odd gives the excess $\frac32$ or $2$, never $\delta_{a+b}$; this is why Lemma~\ref{lem:neutral} uses arcs of excess $0$ in the even block. Similarly, suppose that every die of a cycle in $G_n$ is padded with the same $t\ge1$ fixed faces, each of them below or above all other faces. By Lemmas~\ref{lem:blocks} and~\ref{lem:basic}(a) this changes the excess of every arc by at most $-t/2$, whereas an arc of $G_{n+t}$ needs the change $\delta_{n+t}-\delta_n\ge-\frac12$. So $t=1$ and $n$ is even, as in Lemma~\ref{lem:lift}. This is why the padding construction of~\cite{Omega} has to vary the padding along the cycle.
\end{remark}

\section{Cycles in direct products}\label{sec:products}

A \emph{closed walk} of length $L$ in a digraph is a sequence $(u_k)_{k\in\Z_L}$ of vertices with $u_k\to u_{k+1}$ for all $k$. Write $\PC(n)$ for the set of lengths of cycles of $G_n$.

\begin{lemma}[Pairing]\label{lem:pair}
Let $L\ge3$, let $(u_k)_{k\in\Z_L}$ and $(v_k)_{k\in\Z_L}$ be closed walks such that $k\mapsto(u_k,v_k)$ is injective on $\Z_L$, and put $Z_k=\sigma(u_k,v_k)$.
\begin{enumerate}
\item[(a)] If $a$ and $b$ are odd and the two walks lie in $G_a$ and $G_b$, respectively, then $(Z_k)_{k\in\Z_L}$ is a cycle of length $L$ in $G_{a+b}$.
\item[(b)] If $m\ge1$, $a$ is even and the two walks lie in $G_m$ and $H_a$, respectively, then $(Z_k)_{k\in\Z_L}$ is a cycle of length $L$ in $G_{m+a}$.
\end{enumerate}
\end{lemma}

\begin{proof}
Immediate from Lemmas~\ref{lem:stack} and~\ref{lem:neutral}.
\end{proof}

\begin{definition}\label{def:flag}
A \emph{flagged cycle} in a digraph $\Gamma$ is a pair $(C,D)$, where $C=(c_0,\dots,c_{\ell-1})$ is a cycle of $\Gamma$ and $D=(c_0,d_1,d_2)$ is a cycle of length $3$ of $\Gamma$ with $V(C)\cap V(D)=\{c_0\}$, that is, with $d_1,d_2\notin V(C)$. Its length is $\ell$, $c_0$ is its \emph{root}, and $D$ is its \emph{flag}. Write $\FC(n)$ for the set of lengths of flagged cycles of $G_n$.

A \emph{gadget of length $p$} in $G_b$ consists of a vertex $e_0$, a cycle $F=(e_0,f_1,f_2)$ of length $3$, a cycle $P=(e_0,p_1,\dots,p_{p-1})$ with $V(P)\cap V(F)=\{e_0\}$, and cycles $Q_4$ and $Q_5$ of lengths $4$ and $5$ through $e_0$.
\end{definition}

Since every integer $m\ge3$ is a non-negative integer combination of $3$, $4$ and $5$, a gadget provides, for every $m\in\{0\}\cup[3,\infty)$, a closed walk $\Omega_m$ of length $m$ that starts and ends at $e_0$: concatenate copies of $F$, $Q_4$ and $Q_5$, each started at $e_0$.

Lifts preserve flagged cycles, because $\lambda$ is an injective arc-preserving map. Hence
\begin{equation}\label{eq:liftsets}
  \PC(n)\subseteq\PC(n+1),\qquad \FC(n)\subseteq\FC(n+1)\qquad(n\text{ even}).
\end{equation}

\begin{lemma}[Coprime product]\label{lem:prod}
\leavevmode
\begin{enumerate}
\item[(a)] Let $a$ and $b$ be odd, and let $(C,D)$ and $(C',D')$ be flagged cycles in $G_a$ and $G_b$ whose lengths $\ell$ and $\ell'$ are coprime. Then $G_{a+b}$ contains a flagged cycle of length $\ell\ell'$.
\item[(b)] Let $m\ge1$ and let $a$ be even. If $G_m$ contains a cycle of length $k$ and $H_a$ contains a cycle of length $h$, where $k$ and $h$ are coprime, then $G_{m+a}$ contains a cycle of length $kh$.
\end{enumerate}
\end{lemma}

\begin{proof}
(a) For $k\in\Z_{\ell\ell'}$ let $u_k=c_{k\bmod\ell}$ and $v_k=c'_{k\bmod\ell'}$. By the Chinese remainder theorem $k\mapsto(u_k,v_k)$ is injective, so Lemma~\ref{lem:pair}(a) gives a cycle $Z=(\sigma(u_k,v_k))_k$ of length $\ell\ell'$. Let $D^*=(\sigma(c_0,c'_0),\sigma(d_1,d'_1),\sigma(d_2,d'_2))$; by Lemma~\ref{lem:stack} this is a cycle of length $3$, and its first vertex is $Z_0$. Every vertex of $Z$ has the form $\sigma(u,\cdot)$ with $u\in V(C)$, whereas $d_1,d_2\notin V(C)$. Hence $V(D^*)\cap V(Z)=\{Z_0\}$.

(b) Let $(c_i)_{i\in\Z_k}$ and $(q_i)_{i\in\Z_h}$ be the two cycles. For $t\in\Z_{kh}$ let $x_t=c_{t\bmod k}$ and $y_t=q_{t\bmod h}$. By the Chinese remainder theorem $t\mapsto(x_t,y_t)$ is injective, and Lemma~\ref{lem:pair}(b) gives a cycle of length $kh$ in $G_{m+a}$.
\end{proof}

\begin{lemma}[Pairing with a gadget]\label{lem:padgadget}
Let $a$ and $b$ be odd and suppose that $G_b$ contains a gadget. Then $\PC(a)\subseteq\PC(a+b)$ and $\FC(a)\subseteq\FC(a+b)$.
\end{lemma}

\begin{proof}
Let $C$ be a cycle of length $\ell\ge3$ in $G_a$. Pair $u_k=c_k$ with the closed walk $v=\Omega_\ell$; the map $k\mapsto(u_k,v_k)$ is injective because $C$ is a cycle. If $(C,D)$ is flagged, then $D^*=(\sigma(c_0,e_0),\sigma(d_1,f_1),\sigma(d_2,f_2))$ is a flag for the new cycle, by the argument of Lemma~\ref{lem:prod}(a).
\end{proof}

The key lemma lets the length grow by any multiple of $3$ below the gadget length.

\begin{lemma}[Detour]\label{lem:detour}
Let $a$ and $b$ be odd. Let $(C,D)$ be a flagged cycle of length $\ell$ in $G_a$, and suppose that $G_b$ contains a gadget of length $p$. Let $j\ge1$ satisfy $3j<p$ and
\[
  q:=\ell+3j-p\in\{0\}\cup[3,\infty).
\]
Then $G_{a+b}$ contains a flagged cycle of length $L=\ell+3j$.
\end{lemma}

\begin{proof}
Write $D=(d_0,d_1,d_2)$ with $d_0=c_0$. Define two closed walks of length $L$, indexed by $k\in\{0,\dots,L-1\}$:
\begin{align*}
  u_k&=c_k\quad(0\le k<\ell),\qquad u_{\ell+3i+r}=d_r\quad(0\le i<j,\ r\in\{0,1,2\}),\\
  v&=\Omega_q\cdot P,\quad\text{that is, } v_k=\Omega_q(k)\ (0\le k<q),\qquad v_{q+s}=p_s\ (0\le s<p),
\end{align*}
where $p_0=e_0$. Thus $u$ runs once around $C$ and then $j$ times around $D$, and $v$ runs around $\Omega_q$ and then once around $P$. Both are closed walks, $u_0=c_0$ and $v_0=e_0$. Call $[\ell,L)$ the \emph{window}. Since $3j<p$, we have $q<\ell$, so $1\le k-q\le p-1$ and hence $v_k=p_{k-q}\ne e_0$ for every $k$ in the window.

\emph{Injectivity.} Suppose that $k<k'$ and $u_k=u_{k'}$. Both cannot lie in $[0,\ell)$, since $C$ is a cycle. If $k<\ell\le k'$, then $c_k\in V(C)\cap V(D)=\{c_0\}$, so $k=0$ and $v_k=e_0\ne v_{k'}$. If both lie in the window, then $v_k=p_{k-q}\ne p_{k'-q}=v_{k'}$, because $1\le k-q<k'-q\le p-1$. So $k\mapsto(u_k,v_k)$ is injective, and Lemma~\ref{lem:pair}(a) gives a cycle $Z=(\sigma(u_k,v_k))_k$ of length $L$.

\emph{Flag.} Let $D^*=(\sigma(c_0,e_0),\sigma(d_1,f_1),\sigma(d_2,f_2))$, a cycle of length $3$ whose first vertex is $Z_0$. If $\sigma(d_r,f_r)=Z_k$ for some $r\in\{1,2\}$, then $u_k=d_r$. This forces $k$ to lie in the window, so $v_k\in V(P)\setminus\{e_0\}$, which contradicts $f_r\in V(F)\setminus\{e_0\}$ and $V(P)\cap V(F)=\{e_0\}$. Hence $V(D^*)\cap V(Z)=\{Z_0\}$.
\end{proof}

\section{Seeds}\label{sec:seeds}

\begin{proposition}[Computer-verified seeds]\label{prop:seeds}
\leavevmode
\begin{enumerate}
  \item[(S1)] $G_7$ contains a gadget of length $61$.
  \item[(S2)] For every $7\le n\le 13$ and every $3\le\ell\le60$, $G_n$ contains a cycle of length~$\ell$.
  \item[(S3)] For every $a\in\{7,9,11,13\}$, $G_a$ contains flagged cycles of lengths $61$, $62$, $63$ and $64$.
\end{enumerate}
\end{proposition}

All seeds are explicit lists of dice. The gadget is printed in Appendix~\ref{app:gadgets}. It is also contained in the supplementary file \texttt{base\_certificates.json} of~\cite{Genkin1} (together with a gadget in $G_9$, which was used there only for the omitted bound $c(n)\ge2^{(n+4)/5}$), and the $406$ cycles of (S2) and the $16$ flagged cycles of (S3) are in the file \texttt{base\_intervals.json} there. Verifying a seed means checking that the listed dice are valid and pairwise distinct, that each consecutive pair, including the closing pair, has exactly $W_n$ winning pairs of faces, and that the stated intersections hold. Two separately written programs that share no code do this (Section~\ref{sec:comp}). The seeds were found by a randomised depth-first search in the induced subgraphs of $G_n$ on the dice that use only the values $1,\dots,6$ or $1,\dots,7$.

\section{Proof of Theorem~\ref{thm:A}}\label{sec:A}

Fix the gadget of length $p=61$ in $G_7$ from (S1). For odd $a\ge7$ write $a=a_0+8t$ with $a_0\in\{7,9,11,13\}$ and $t\ge0$, and put $M(a)=64+60t$.

\begin{claim*}
For every odd $a\ge7$ we have $\PC(a)\supseteq[3,M(a)]$ and $\FC(a)\supseteq[61,M(a)]$.
\end{claim*}

\begin{proof}
For $t=0$ this is (S2) and (S3). Suppose that it holds for $a$, and let $a'=a+7$, which is even. By Lemma~\ref{lem:padgadget}, $\PC(a')\supseteq\PC(a)$ and $\FC(a')\supseteq\FC(a)$. Let $64\le L\le M(a)+60$. We claim that there is $j\in[1,20]$ with $\ell:=L-3j\in[61,M(a)]$. If $L\le M(a)+3$, take $j=1$. Otherwise take $j=\lceil (L-M(a))/3\rceil\le20$; then $\ell\le M(a)$ and $\ell\ge L-(L-M(a)+2)=M(a)-2\ge61$. Now $3j\le60<61=p$ and $q=L-61\ge3$, so Lemma~\ref{lem:detour}, applied to a flagged cycle of length $\ell$ in $G_a$, gives $L\in\FC(a')$. Hence $\FC(a')\supseteq[61,M(a)+60]$ and $\PC(a')\supseteq[3,M(a)+60]$. Lifting to $a'+1=a+8$ with~\eqref{eq:liftsets} completes the induction, since $M(a+8)=M(a)+60$.
\end{proof}

\begin{proof}[Proof of Theorem~\ref{thm:A}]
Let $B(n)=\lfloor (15n-67)/2\rfloor$.
\begin{itemize}
  \item \emph{Odd $n\ge7$.} Here $n=a_0+8t$ with $t\ge(n-13)/8$, so the claim gives $\PC(n)\supseteq[3,64+60t]$, and $64+60t\ge(15n-67)/2$.
  \item \emph{Even $n\ge14$.} Let $a=n-7=a_0+8t$, so that $t\ge(n-20)/8$. The induction step above shows that $\PC(n)\supseteq[3,M(a)+60]$, and $M(a)+60\ge 124+\tfrac{15}{2}(n-20)\ge B(n)$.
  \item \emph{$n\in\{8,10,12\}$.} Here $B(n)\le56$, so (S2) suffices.
\end{itemize}
Finally, $n+1\le B(n)$ for every $n\ge7$.
\end{proof}

\section{Cycle packings and the exact circumferences}\label{sec:exact}

Let $\Gamma$ be a finite digraph without loops. Recall that a cycle packing of $\Gamma$ is a set of vertex-disjoint cycles, and let $\nu(\Gamma)$ be the largest number of vertices covered by a cycle packing. Trivially the circumference of $\Gamma$ is at most $\nu(\Gamma)$. The number $\nu(\Gamma)$ is the optimum of an assignment problem: cycle packings correspond to permutations $\pi$ of $V(\Gamma)$ such that $x\to\pi(x)$ is an arc whenever $\pi(x)\neq x$, and $\nu(\Gamma)$ is the largest number of non-fixed points of such a permutation. The following lemma is the weak-duality half of the corresponding linear program. It is what our certificates use.

\begin{lemma}\label{lem:dual}
Let $u,v\colon V(\Gamma)\to\Z$ satisfy
\[
u(x)+v(y)\le0\ \text{ for every arc } x\to y,\qquad u(x)+v(x)\le1\ \text{ for every vertex } x.
\]
Then every cycle packing of $\Gamma$ covers at most $|V(\Gamma)|-\sum_{x}\bigl(u(x)+v(x)\bigr)$ vertices.
\end{lemma}

\begin{proof}
Let the packing cover the set $S$, and let $\pi$ be the permutation of $V(\Gamma)$ that maps every
$x\in S$ to its successor on its cycle and fixes every $x\notin S$. Since $\pi$ is a bijection,
\[
\sum_x u(x)+\sum_x v(x)=\sum_x\bigl(u(x)+v(\pi(x))\bigr)
\le \sum_{x\in S}0+\sum_{x\notin S}1=|V(\Gamma)|-|S|.\qedhere
\]
\end{proof}

By total unimodularity of the assignment polytope (see e.g.~\cite[Ch.~17]{Schrijver}), there is always a pair $(u,v)$ for which the bound of Lemma~\ref{lem:dual} equals $\nu(\Gamma)$. We compute $\nu(\Gamma)$ and an optimal permutation $\pi$ with a min-cost assignment solver~\cite{ortools}, by giving every arc cost $0$ and every fixed point cost $1$. An optimal dual can then be read off from shortest-path distances in the residual graph of $\pi$. If $\pi$ has a single non-trivial cycle, this cycle is a longest cycle of $\Gamma$. Otherwise we try to \emph{patch} the cycles of $\pi$ together without losing vertices, as in Karp's patching heuristic for the travelling salesman problem~\cite{Karp}. If $C\neq C'$ are cycles of the packing and $x\in C$, $y\in C'$ satisfy $x\to\pi(y)$ and $y\to\pi(x)$, then swapping the successors of $x$ and $y$ merges $C$ and $C'$ into one cycle on $V(C)\cup V(C')$.

In a digraph whose only non-trivial strong component is $S$, a certificate on $S$ extends to the whole graph. Let $\psi$ be a topological numbering of the strong components, so that $\psi(x)<\psi(y)$ for every arc $x\to y$ between different components. Let $K$ be a positive integer with $K>u(x)$ and $K\ge v(x)$ for all $x\in S$. Put $u(x)=K\psi(x)$ and $v(x)=1-K\psi(x)$ for $x\notin S$, and replace $u(x)$ by $u(x)+K\psi(S)$ and $v(x)$ by $v(x)-K\psi(S)$ for $x\in S$. One checks directly that the hypotheses of Lemma~\ref{lem:dual} then hold on all of $\Gamma$, with the same bound. Our certificates are of this global form, so that checking them requires no knowledge of the strong components.

We now turn to the graphs $G_n$. Table~\ref{tab:stats} lists basic data for $6\le n\le12$. For $7\le n\le10$ and for $n=12$ the graph $G_n$ has exactly one non-trivial strong component (for $n=10$ see also~\cite{Callens}, and for $n=12$ see~\cite[Section~7]{Genkin3}; for $n=6$ there are two, with $7$ vertices each~\cite{Easlick}). Table~\ref{tab:G} summarises the computation described above for $7\le n\le 11$, and the corresponding computation of~\cite{Genkin3} for $n=12$. For $n=11$ the graph has about $2\cdot10^9$ arcs, too many to store. We therefore solved the assignment problem over all dice by column generation (Section~\ref{sec:comp}). The resulting dual is valid for all of $G_{11}$ directly, without strong components; we did not compute the strong components of $G_{11}$. The note~\cite{Genkin3} treats $G_{12}$, which has about $2.6\cdot10^{10}$ arcs, in the same way, with a pricing step that finds violated arcs exactly without testing all ordered pairs of dice one by one.

\begin{table}[ht]
\centering
\begin{tabular}{rrrrrrr}
\toprule
$n$ & $|V(G_n)|$ & arcs & largest SCC & $\#3$-cycles & $\#4$-cycles & $\#5$-cycles\\
\midrule
6 & 462 & 5\,491 & 7 & 6 & 0 & 0\\
7 & 1\,716 & 89\,153 & 1\,081 & 6\,872 & 37\,397 & 694\,962\\
8 & 6\,435 & 956\,307 & 4\,321 & 84\,169 & 1\,906\,124 & 75\,100\,336\\
9 & 24\,310 & 12\,528\,131 & 20\,451 & 6\,604\,699 & 826\,199\,427 & --\\
10 & 92\,378 & 157\,244\,770 & 81\,791 & -- & -- & --\\
11 & 352\,716 & 2\,075\,432\,216 & -- & -- & -- & --\\
12 & 1\,352\,078 & 26\,467\,611\,063 & 1\,290\,269 & -- & -- & --\\
\bottomrule
\end{tabular}
\medskip
\caption{Basic data for $G_n$: the numbers of vertices and arcs, the number of vertices of the largest strong component, and the numbers of cycles of lengths $3$, $4$ and $5$ (Section~\ref{sec:comp}); a dash means that the number was not computed. The row $n=12$ is from~\cite{Genkin3}.}
\label{tab:stats}
\end{table}

\begin{table}[ht]
\centering
\begin{tabular}{rrrrr}
\toprule
$n$ & $\nu(G_n)$ & cycles in $\pi$ & $c(n)$ & $c(n)/|V(G_n)|$\\
\midrule
7 & 797 & 8 & 797 & 0.4645\\
8 & 3\,482 & 10 & 3\,482 & 0.5411\\
9 & 18\,893 & 9 & 18\,893 & 0.7772\\
10 & 77\,403 & 8 & 77\,403 & 0.8379\\
11 & 319\,115 & 18 & 319\,115 & 0.9047\\
12 & 1\,255\,103 & 9 & 1\,255\,103 & 0.9283\\
\bottomrule
\end{tabular}
\medskip
\caption{Exact circumference of $G_n$. The column ``cycles in $\pi$'' gives the number of cycles of the optimal assignment that was computed; in every case patching merged them into one cycle. The row $n=12$ is from~\cite{Genkin3}.}
\label{tab:G}
\end{table}

\begin{proof}[Proof of Theorem~\ref{thm:exact}]
For each $n\in\{7,\dots,11\}$ the supplementary file \texttt{cert\_G}$n$\texttt{.json.gz} of~\cite{Genkin2} contains a list of $\ell$ dice, where $\ell$ is the value of $c(n)$ in Table~\ref{tab:G}, and two integer vectors $u,v$ indexed by all dice of $G_n$. The program \texttt{verify\_circ.py} checks that the listed dice are distinct, that each beats the next one (cyclically) in exactly $W_n$ pairs of faces, and that $(u,v)$ satisfies the hypotheses of Lemma~\ref{lem:dual} on all of $G_n$ with $|V(G_n)|-\sum(u+v)=\ell$. The arcs are enumerated from scratch, by computing $w(X,Y)$ for all ordered pairs of dice. For $n=12$ the supplementary file \texttt{cert\_G12.json.gz} of~\cite{Genkin3} is a certificate of the same kind, and two independently written programs check it in the same way; both test the dual on every arc of $G_{12}$ \cite[Section~5]{Genkin3}. In each case, by Lemma~\ref{lem:dual} every cycle packing of $G_n$ covers at most $\ell$ dice, so $c(n)\le\nu(G_n)\le \ell$, and the listed cycle gives $c(n)\ge \ell$.
\end{proof}

\begin{remark}[The gap for $n=7$]\label{rem:G7}
The non-trivial strong component $S$ of $G_7$ has $1081$ vertices and $53\,389$ arcs. By Theorem~\ref{thm:exact} a longest cycle misses $284$ of them, so $S$ is far from Hamiltonian. Part of the gap has a transparent cause. Within $S$, each of the twelve dice
\begin{gather*}
\mathtt{1223347},\ \mathtt{1223337},\ \mathtt{1123367},\ \mathtt{1123357},\ \mathtt{1123347},\ \mathtt{1123337},\\
\mathtt{1113467},\ \mathtt{1113457},\ \mathtt{1113447},\ \mathtt{1113367},\ \mathtt{1113357},\ \mathtt{1113347}
\end{gather*}
has $\mathtt{2222226}$ as its \emph{only} out-neighbour. A cycle through one of them must continue to $\mathtt{2222226}$, so a cycle contains at most one of them. In the same way, $15$ dice in $S$ have $\mathtt{1133333}$ as their only out-neighbour in $S$, and $2$ dice have $\mathtt{1114445}$. The map $X\mapsto 8-X=\{8-x:x\in X\}$ satisfies $w(8-X,8-Y)=w(Y,X)$, so it is an involution of $V(G_7)$ that reverses all arcs (for $n=6$ this is Corollary~1 of the first version of~\cite{Easlick}, and the third version of~\cite{Easlick} proves the analogous statement for the map $X\mapsto n+1-X$ on every $G_n$, in its Proposition~2); in particular it maps $S$ to itself. It turns the three families above into families of $12$, $15$ and $2$ dice whose only in-neighbour in $S$ is $\mathtt{2666666}$, $\mathtt{5555577}$ and $\mathtt{3444777}$, respectively. These six families are pairwise disjoint, and a cycle meets each of them in at most one die. This elementary argument only gives $c(7)\le1081-2(11+14+1)=1029$. The optimal dual for $n=7$ combines many such local obstructions: on $S$, before the extension to all dice described above, its values lie in $[0,12]$ for $u$ and in $[-12,0]$ for $v$. (In \texttt{cert\_G7.json.gz} they appear shifted by $K\psi(S)=13\cdot331=4303$.)
\end{remark}

Following~\cite{BFG}, we call a digraph \emph{weakly pancyclic} if it contains a cycle of every length between its girth and its circumference. For $n\ge6$ the girth of $G_n$ is $3$: the graph $G_n$ has no loops and no cycles of length $2$ (Section~\ref{sec:blocks}), and it contains cycles of length $3$ (Theorem~\ref{thm:few}).

\begin{remark}[Weak pancyclicity for $7\le n\le12$]\label{rem:pancyc}
For $7\le n\le12$ the graph $G_n$ is weakly pancyclic: it contains a cycle of every length from $3$ to $c(n)$. This was first shown by littlenoob-cccp~\cite{LN}, which answered the question of~\cite[Problem~9.3]{Genkin1} for these $n$. That proof obtains all these lengths from the longest cycles in our certificates: it keeps the first two arcs of a suitable rotation and deletes vertices, using at most $61$ further arcs for each $n$. We confirm the result with a different certificate, in which each length below $c(n)$ comes from a single chord of the certified longest cycle. Indeed, if $C=(c_0,\dots,c_{L-1})$ is a cycle and $c_i\to c_{i+s}$ is an arc for some $s$ with $2\le s\le L-2$ (indices modulo $L$), then $(c_{i+s},c_{i+s+1},\dots,c_{i-1},c_i)$ is a cycle of length $L-s+1$. The program \texttt{pancyclic\_check.py} finds such a chord for every span $s$ in each of the longest cycles listed in \texttt{cert\_G}$n$\texttt{.json.gz} for $7\le n\le11$ of~\cite{Genkin2} and in \texttt{cert\_G12.json.gz} of~\cite{Genkin3}, and it checks every chord by counting all pairs of faces (Section~\ref{sec:comp}). The same check applies to the longest cycles of $H_6$, $H_8$ and $H_{10}$ in \texttt{cert\_G6\_w18.json.gz}, \texttt{cert\_G8\_w32.json.gz} and \texttt{cert\_G10\_w50.json.gz} of~\cite{Genkin2}, of lengths $219$, $5055$ and $83\,072$ (Table~\ref{tab:H}). Moreover, for every even $a\ge4$ the die $Y$ with $a/2$ faces $1$ and $a/2$ faces $a$ and the die $Y'$ with $a/2$ faces $2$ and $a/2$ faces $3$ satisfy $w(Y,Y')=w(Y',Y)=a^2/2$, so that $H_a$, which has no loops, has a cycle of length $2$. Hence $H_6$, $H_8$ and $H_{10}$ are weakly pancyclic as well.
\end{remark}

\section{Phase-shifted products and the growth rate}\label{sec:growth}

When the lengths $k$ and $h$ of cycles in $G_m$ and in $H_a$ are coprime, Lemma~\ref{lem:prod}(b) gives a cycle of length $kh$ in $G_{m+a}$. When $h\mid k$, the same construction only gives length $k$. The next lemma repairs this.

\begin{lemma}[Phase-shifted product]\label{lem:phase}
Let $a$ be even, let $(Q,D)$ be a flagged cycle in $H_a$ of prime length $h\ge5$, with $Q=(q_0,\dots,q_{h-1})$ and $D=(q_0,d_1,d_2)$, and let $C$ be a cycle in $G_m$ of length $k$ with $h\mid k$. Put $\kappa=k/h$ and $j=h-\lceil (h-3)/\kappa\rceil$. Then $j\ge3$, and $G_{m+a}$ contains a cycle of length $jk$. In particular, if $k\ge h(h-3)$, then $G_{m+a}$ contains a cycle of length $(h-1)k$.
\end{lemma}

\begin{proof}
If $\kappa=1$ then $j=3$, and if $\kappa\ge2$ then $j\ge h-(h-3)/2\ge4$, since $h$ is odd. Write $C=(c_0,\dots,c_{k-1})$ and let $T=jk$. A \emph{$Q$-lap} is the walk $q_0,q_1,\dots,q_{h-1}$ and a \emph{$D$-lap} is the walk $q_0,d_1,d_2$. Both start at $q_0$, and the last vertex of each lap has an arc to $q_0$. Let $M=j\kappa-3\ge0$. The choice of $j$ gives $j\kappa\le h\kappa-(h-3)$, so $M\le h(\kappa-1)$. Hence we can write $M=m_0+\dots+m_{h-1}$ with integers $0\le m_i\le\kappa-1$. Let $(y_t)_{t\in\Z_T}$ be the walk that consists of $h$ \emph{blocks}, where block $i$ ($0\le i<h$) is $m_i$ $Q$-laps followed by one $D$-lap. Its length is $hM+3h=hj\kappa=T$, and it is closed. Let $x_t=c_{t\bmod k}$, which is closed because $k\mid T$.

By Lemma~\ref{lem:pair}(b) it suffices to show that $t\mapsto(x_t,y_t)$ is injective on $\{0,\dots,T-1\}$. Call $\tau\in[0,T)$ a \emph{lap start} if a lap begins at time $\tau$. We first show that distinct lap starts are incongruent modulo $k$. Let $S_i$ be the start of block $i$, so that $S_i=h(m_0+\dots+m_{i-1})+3i\equiv 3i\pmod h$. The lap starts of block $i$ are $S_i+rh$ for $0\le r\le m_i$, and all of them are $\equiv3i\pmod h$. Since $h$ is a prime different from $3$, the residues $3i$ for $0\le i<h$ are distinct modulo $h$, and therefore modulo $k$. So lap starts in different blocks are incongruent modulo $k$. Within block $i$, $S_i+rh\equiv S_i+r'h\pmod k$ means that $\kappa$ divides $r-r'$, which forces $r=r'$ because $0\le r,r'\le m_i\le\kappa-1$.

Now let $0\le s<t<T$ with $(x_s,y_s)=(x_t,y_t)$. Since $Q$ is a cycle and $d_1,d_2\notin V(Q)$, the vertex $y_s=y_t$ determines its \emph{offset}, the time elapsed since the start of the current lap: offset $0$ if it is $q_0$, offset $\ell$ if it is $q_\ell$, and offset $1$ or $2$ if it is $d_1$ or $d_2$. Let $\tau_s,\tau_t$ be the starts of the laps containing $s$ and $t$. Then $s-\tau_s=t-\tau_t$. Also $x_s=x_t$ gives $s\equiv t\pmod k$, so $\tau_s\equiv\tau_t\pmod k$, and therefore $\tau_s=\tau_t$ by the previous paragraph. Hence $s=t$, a contradiction.

For the last statement, if $k\ge h(h-3)$ then $\kappa\ge h-3$, so $\lceil(h-3)/\kappa\rceil=1$ and $j=h-1$.
\end{proof}

\begin{remark}\label{rem:phase}
\leavevmode
\begin{enumerate}
\item The flag may be replaced by a $2$-cycle $(q_0,d_1)$ of $H_a$ with $d_1\notin V(Q)$: the lap starts of block $i$ are then $\equiv 2i\pmod h$, and $h$ is odd. More generally, a cycle $D$ of length $\ell$ through $q_0$ with $V(D)\cap V(Q)=\{q_0\}$ and $\gcd(\ell,h)=1$ can serve as a flag; in the proof, $3$ is replaced by $\ell$.
\item The same proof applies to odd blocks, with Lemma~\ref{lem:pair}(a) in place of Lemma~\ref{lem:pair}(b) and with the lift of Lemma~\ref{lem:lift}. Let $q\ge5$ be prime and let $G_b$ contain a flagged cycle of length $q$, where $b$ is odd. Then, for odd $m$, a cycle of $G_m$ whose length $k$ is divisible by $q$ and satisfies $k\ge q(q-3)$ yields a cycle of length $(q-1)k$ in $G_{m+b+1}$, at the cost of $b+1$ faces. The bootstrap in the proof of Theorem~\ref{thm:growth} below then works in the same way. The computations of Section~\ref{sec:exact} also produced flagged cycles of prime lengths $797$, $3469$, $18\,869$ and $77\,383$ in $G_7,\dots,G_{10}$ (they are included in the certificates). With $797$ in $G_7$ and $18\,869$ in $G_9$ this gives the constants $\log_2(796)/8=1.2045\ldots$ and $\log_2(18868)/10=1.4203\ldots$. Neutral blocks cost no extra face, and this is why they do better.
\end{enumerate}
\end{remark}

\begin{proof}[Proof of Theorem~\ref{thm:growth}]
Let $n\ge2a+7$ and $t=\lfloor(n-7)/a\rfloor\ge2$, and write $n=n_0+ta$ with $7\le n_0\le a+6$. By Theorem~\ref{thm:A}, $G_{n_0}$ contains a cycle $C_0$ of some length $k_0\ge8$. Relabelling $Q$, we may assume that the cycle of length $3$ meets $Q$ in $q_0$, so that $H_a$ contains a flagged cycle $(Q,D)$ of length $h$. We first produce a cycle of length $k_1$ in $G_{n_0+a}$ with $h\mid k_1$ and $\kappa_1:=k_1/h\ge3$. If $h\nmid k_0$, then $\gcd(k_0,h)=1$ because $h$ is prime, and Lemma~\ref{lem:prod}(b) gives $k_1=hk_0$, so $\kappa_1=k_0\ge8$. If $h\mid k_0$, Lemma~\ref{lem:phase} gives $k_1=j_0k_0$ with $j_0\ge3$, so $h\mid k_1$ and $\kappa_1=j_0k_0/h\ge3$.

Next apply Lemma~\ref{lem:phase} to the cycle of length $k_1$. Since $\lceil x\rceil\le x+1-1/\kappa_1$ for every $x\in\frac1{\kappa_1}\Z$, the factor satisfies $j_1\ge h-1-(h-4)/\kappa_1$. So $G_{n_0+2a}$ has a cycle of length
\[
k_2=j_1k_1=j_1h\kappa_1\ \ge\ h\bigl((h-1)\kappa_1-h+4\bigr)\ \ge\ h(2h+1)\ \ge\ \max\{(h-1)^2,\;h(h-3)\},
\]
using $\kappa_1\ge3$, and $h\mid k_2$. For $i\ge2$ we have inductively $h\mid k_i$ and $k_i\ge h(h-3)$, so Lemma~\ref{lem:phase} gives a cycle of length $k_{i+1}=(h-1)k_i$ in $G_{n_0+(i+1)a}$. Hence $G_n$ has a cycle of length $k_t=(h-1)^{t-2}k_2\ge(h-1)^t$.
\end{proof}

\begin{proposition}\label{prop:H}
The neutral graph $H_{10}$ has circumference exactly $83\,072$, and it contains a flagged cycle of length $83\,071$, which is prime. The neutral graph $H_8$ has circumference exactly $5055$ and contains a flagged cycle of prime length $5051$. The neutral graph $H_{12}$ contains a flagged cycle of prime length $1\,261\,177$, and the neutral graph $H_{14}$ contains a flagged cycle of prime length $19\,195\,963$.
\end{proposition}

\begin{proof}
The certificates \texttt{cert\_G10\_w50.json.gz} and \texttt{cert\_G8\_w32.json.gz} of~\cite{Genkin2} have the same format as in Section~\ref{sec:exact}, with $w(X,Y)=a^2/2$ in place of $W_n$, and, like all the certificates, also list a flagged cycle. They are checked by \texttt{verify\_circ.py}. The flagged cycle in $H_{12}$ is listed in \texttt{flagged\_H12.json.gz} and is checked by \texttt{verify\_flagged.py}. The flagged cycle in $H_{14}$ is listed in \texttt{cert\_H14\_h19195963.txt.gz}, a file of version~2 of~\cite{Genkin2}, and is checked by \texttt{verify\_H14.py} and \texttt{check\_H14.py} (Section~\ref{sec:comp}).
\end{proof}

\begin{proof}[Proof of Corollary~\ref{cor:rate}]
Apply Theorem~\ref{thm:growth} with $a=10$ and $h=83\,071$, with $a=12$ and $h=1\,261\,177$, and with $a=14$ and $h=19\,195\,963$ (Proposition~\ref{prop:H}). Then $\log_2c(n)\ge\lfloor (n-7)/14\rfloor\log_2 19195962$ for $n\ge35$; divide by $n$ and let $n\to\infty$.
\end{proof}

With $H_8$ instead one obtains $c(n)\ge5050^{\lfloor(n-7)/8\rfloor}$ for $n\ge23$, and the constant $\log_2(5050)/8=1.5377\ldots$. We have also checked the construction itself on explicit examples. The program \texttt{product.py} of~\cite{Genkin2} builds the products of Lemmas~\ref{lem:prod}(b) and~\ref{lem:phase} literally, starting from an explicit $8$-cycle in $G_7$ (listed in \texttt{product.py}) and a flagged $13$-cycle of $H_8$, and verifies the resulting cycles of lengths $104$, $1144$, $13\,728$ and $164\,736$ in $G_{15}$, $G_{23}$, $G_{31}$ and $G_{39}$. These lengths are exactly those predicted by the proof of Theorem~\ref{thm:growth}.

\section{Cycles with few face values}\label{sec:few}

In this section a die with faces in $[r]$ is described by its count vector $(x_1,\dots,x_r)$, where $x_a$ is the number of faces equal to~$a$ (so, unlike elsewhere in the paper, $x_a$ is a multiplicity, not a face value). Thus $x_1+\dots+x_r=n$, and
\[
  w(X,Y)=\sum_{a>b}x_ay_b=\sum_{a=2}^{r}x_a\,Y_{a-1},\qquad\text{where } Y_j=y_1+\dots+y_j .
\]
Let $G_n^{(r)}$ be the subgraph of $G_n$ induced by the dice with all faces in $[r]$. If the dice of a cycle $C$ of $G_n$ together use the values $a_1<\dots<a_r$, then replacing $a_i$ by $i$ on every face preserves all comparisons between faces, hence all win counts, and it keeps distinct dice distinct; so $C$ becomes a cycle of $G_n^{(r)}$. Hence $v(n)$ is the least $r$ for which $G_n^{(r)}$ has a cycle.

\begin{lemma}\label{lem:four}
For every $n\ge1$ the graph $G_n^{(4)}$ has no cycle.
\end{lemma}

\begin{proof}
For a die $X$ with faces in $[4]$ let $h(X)=x_3+x_4$ be its number of faces at least~$3$. Suppose that $X\to Y\to Z$ in $G_n^{(4)}$. Collecting the terms that contain $y_b$, we get
\[
  w(X,Y)+w(Y,Z)=y_1(x_2+x_3+x_4)+y_2(x_3+x_4+z_1)+y_3(x_4+z_1+z_2)+y_4(z_1+z_2+z_3).
\]
The first and the last coefficient are at most $n$, and the two middle ones are at most $M=x_3+x_4+z_1+z_2$. Since $y_1+\dots+y_4=n$, this gives $2W_n\le n\max(n,M)$. As $2W_n>n^2$, it follows that $M>n=z_1+z_2+z_3+z_4$, that is, $h(X)>h(Z)$. If $D_0\to D_1\to\dots\to D_{\ell-1}\to D_0$ were a cycle, then, with indices modulo~$\ell$, we would get $h(D_0)>h(D_2)>h(D_4)>\dots>h(D_{2\ell})=h(D_0)$, which is absurd.
\end{proof}

For $n\le4$ we have $G_n^{(4)}=G_n$, so Lemma~\ref{lem:four} also shows, without a computer, that $G_3$ and $G_4$ are acyclic, as Easlick found by computation.

\begin{table}[ht]
\centering
\small
\begin{tabular}{@{}llll@{}}
\toprule
 & $X$ & $Y$ & $Z$\\
\midrule
$n=2k+1$, $k\ge3$ & $(0,1,2k-1,0,1)$ & $(0,k+1,0,1,k-1)$ & $(2,k-3,1,k+1,0)$\\
$n=2k$, $k\ge6$ & $(1,1,2k-4,2,0)$ & $(1,k,1,k-6,4)$ & $(k-2,1,0,k,1)$\\
$n=10$ & $(1,2,7,0,0)$ & $(1,6,0,0,3)$ & $(4,1,0,4,1)$\\
\bottomrule
\end{tabular}
\medskip
\caption{Cycles $X\to Y\to Z\to X$ of length $3$ in $G_n^{(5)}$. Each die is given by its count vector $(x_1,\dots,x_5)$, where $x_a$ is the number of faces equal to~$a$.}
\label{tab:few}
\end{table}

\begin{lemma}\label{lem:five}
For $n=7$ and for every $n\ge9$, the dice $X$, $Y$, $Z$ given by Table~\ref{tab:few} are distinct and form a cycle $X\to Y\to Z\to X$ in $G_n^{(5)}$.
\end{lemma}

\begin{proof}
In the stated ranges all entries are non-negative, and each vector sums to~$n$. We use $w(X,Y)=x_2Y_1+x_3Y_2+x_4Y_3+x_5Y_4$, and we write $(Y_j)$ for $(Y_1,\dots,Y_4)$, and similarly $(X_j)$ and $(Z_j)$.

For $n=2k+1$ we have $W_n=2k^2+2k+1$. The partial sums are $(Y_j)=(0,k+1,k+1,k+2)$, $(Z_j)=(2,k-1,k,2k+1)$ and $(X_j)=(0,1,2k,2k)$, so
\[
\begin{aligned}
  w(X,Y)&=(2k-1)(k+1)+(k+2),\\
  w(Y,Z)&=2(k+1)+k+(k-1)(2k+1),\\
  w(Z,X)&=1+2k(k+1),
\end{aligned}
\]
and all three equal $2k^2+2k+1$.

For $n=2k$ we have $W_n=2k^2+1$. The partial sums are $(Y_j)=(1,k+1,k+2,2k-4)$, $(Z_j)=(k-2,k-1,k-1,2k-1)$ and $(X_j)=(1,2,2k-2,2k)$, so
\[
\begin{aligned}
  w(X,Y)&=1+(2k-4)(k+1)+2(k+2),\\
  w(Y,Z)&=k(k-2)+(k-1)+(k-6)(k-1)+4(2k-1),\\
  w(Z,X)&=1+k(2k-2)+2k,
\end{aligned}
\]
and all three equal $2k^2+1$.

For $n=10$ we have $W_{10}=51$. The partial sums are $(Y_j)=(1,7,7,7)$, $(Z_j)=(4,5,5,9)$ and $(X_j)=(1,3,10,10)$, so $w(X,Y)=2+7\cdot7$, $w(Y,Z)=6\cdot4+3\cdot9$ and $w(Z,X)=1+4\cdot10+10$, and all three equal~$51$.

Finally, the three dice are distinct: in the odd case $Z$ is the only one with a face~$1$, and $X$ has faces~$3$ while $Y$ has none; in the even case and for $n=10$ the numbers of faces~$5$ are $0,4,1$ and $0,3,1$.
\end{proof}

\begin{proof}[Proof of Theorem~\ref{thm:few}]
By Lemma~\ref{lem:four} and the relabelling argument above, every cycle of $G_n$ uses at least $5$ values. For $n=7$ and for $n\ge9$, Lemma~\ref{lem:five} gives a cycle of length~$3$ using at most, and hence exactly, $5$ values; so $v(n)=5$. For $n=6$ and $n=8$ a direct computation (Section~\ref{sec:comp}) shows that $G_6^{(5)}$ ($210$ dice, $926$ arcs) and $G_8^{(5)}$ ($495$ dice, $3998$ arcs) are acyclic, so $v(6),v(8)\ge6$. These two computations also have compact certificates in the spirit of Lemma~\ref{lem:four}: $x_2+3x_3+5x_4+6x_5$ strictly decreases from the first to the last die of every walk of length~$2$ in $G_6^{(5)}$, and $3x_2+5x_3+7x_4+10x_5$ strictly decreases from the first to the last die of every walk of length~$3$ in $G_8^{(5)}$. On the other hand, in the string notation of Section~\ref{sec:blocks}, $\mathtt{223336}\to\mathtt{112555}\to\mathtt{133444}\to\mathtt{223336}$ is a cycle of $G_6$ and $\mathtt{33344456}\to\mathtt{12225666}\to\mathtt{11455555}\to\mathtt{33344456}$ is a cycle of $G_8^{(6)}$, as one checks directly. Hence $v(6)=v(8)=6$. All cycles used in this proof have length~$3$.
\end{proof}

\section{Further data}\label{sec:data}

Table~\ref{tab:H} shows the computation of Section~\ref{sec:exact} for the neutral graphs.

\begin{table}[ht]
\centering
\small
\setlength{\tabcolsep}{2.5pt}
\begin{tabular}{@{}rrrrrrrr@{}}
\toprule
$a$ & $|V(H_a)|$ & arcs & \hd{largest\\SCC} & $\nu(H_a)$ & \hd{circum-\\ference} & \hd{flagged\\prime $h$} & $\frac1a\log_2(h-1)$\\
\midrule
6 & 462 & 11\,262 & 354 & 219 & 219 & 211 & 1.2857\\
8 & 6\,435 & 1\,264\,958 & 5\,815 & 5\,055 & 5\,055 & 5\,051 & 1.5378\\
10 & 92\,378 & 176\,639\,355 & 88\,494 & 83\,072 & 83\,072 & 83\,071 & 1.6342\\
12 & 1\,352\,078 & 29\,077\,064\,362 & $\ge1\,326\,232$ & $\ge1\,261\,177$ & $\ge1\,261\,177$ & 1\,261\,177 & 1.6889\\
14 & 20\,058\,300 & -- & $\ge19\,195\,965$ & $\ge19\,195\,963$ & $\ge19\,195\,963$ & 19\,195\,963 & 1.7282\\
\bottomrule
\end{tabular}
\medskip
\caption{The neutral graphs $H_a$. The circumference is $47.4\%$, $78.6\%$ and $89.9\%$ of $|V(H_a)|$ for $a=6,8,10$, at least $93.2\%$ for $a=12$, and at least $95.7\%$ for $a=14$. For $a=6,8,10$ the largest strong component is the only non-trivial one. The row $a=12$ comes from the sparsified computation of Section~\ref{sec:comp} and gives lower bounds only, except for the number of arcs, which is counted exactly in~\cite[Section~4]{Genkin3}. For $a=14$ only the flagged cycle was computed (Section~\ref{sec:comp}); its $h+2$ dice lie in one strong component.}
\label{tab:H}
\end{table}

\begin{remark}\label{rem:embed}
For odd $n$ the map $X\mapsto X\uplus\{n+1\}$ embeds $G_n$ into $H_{n+1}$. Indeed, by Lemma~\ref{lem:blocks} the excess of an arc of the image is $\delta_n+\eps(\{n+1\},\{n+1\})=\frac12-\frac12=0$. Hence $c(n)$ is at most the circumference of $H_{n+1}$; for example $c(9)=18\,893\le83\,072$ (Table~\ref{tab:H}). Conversely, cycles of neutral graphs produce long cycles of $G_n$ (Theorem~\ref{thm:growth}). So the two families have closely related circumferences.
\end{remark}

\section{Computations and verification}\label{sec:comp}

Except for the programs for Section~\ref{sec:few} and Remark~\ref{rem:pancyc} described below, which are supplementary material of this article, the certificates and programs used in this paper are the supplementary files of the two Zenodo records~\cite{Genkin1} (\zdoi{24399249}) and~\cite{Genkin2} (\zdoi{24413311}; the certificate for $H_{14}$ and its two checkers, but not the programs that found it, are in version~2, \zdoi{24588418}), which remain the data source for this paper, and, for $n=12$, those of the note~\cite{Genkin3} (\zdoi{24921918}). In each of the first two records they are in the folder \texttt{anc} of the file \texttt{supplementary.zip}, together with a file \texttt{README.txt} that describes their formats (the files for $H_{14}$ are separate files of version~2 of~\cite{Genkin2}); the README files and the program outputs use the numbering of the preprints (Theorem~A and Proposition~8.1 of~\cite{Genkin1} are Theorem~\ref{thm:A} and Remark~\ref{rem:G7} here, its remark on few face values is superseded by Theorem~\ref{thm:few}, and Theorem~1 and Lemmas~3.1 and~5.3 of~\cite{Genkin2} are Theorem~\ref{thm:exact} and Lemmas~\ref{lem:dual} and~\ref{lem:phase}). The files of~\cite{Genkin3} are described in Section~5 there. All programs are written in Python~3; the note~\cite{Genkin3} also contains a Lean~4 file.

\subsection*{Seeds and Theorem~\ref{thm:A}}
The record~\cite{Genkin1} contains the seeds of Proposition~\ref{prop:seeds} and two verification programs that share no code (the second was written from the text of the paper alone), which need only the Python standard library and use exact integer arithmetic:
\begin{quote}
\texttt{python verify\_dice.py [NMAX] [NB]}\\
\texttt{python check\_constructions.py [NA] [NB]}
\end{quote}
Both check (S1)--(S3), and both build the cycles given by the proof of Theorem~\ref{thm:A} for every $7\le n\le\mathtt{NMAX}$ (respectively $\mathtt{NA}$), by applying the lemmas of Section~\ref{sec:products} to the seeds, and check them; the default is $45$. Both also check the flagged cycles of the superseded construction behind \cite[Theorem~B]{Genkin1} for odd $n\le\mathtt{NB}$ (default $57$), and \texttt{check\_constructions.py} compares the appendix of~\cite{Genkin1}, whose first gadget is Appendix~\ref{app:gadgets}, with \texttt{base\_certificates.json}. They end with \texttt{ALL CHECKS PASSED} and \texttt{ALL CONSTRUCTION CHECKS PASSED}, respectively. The program \texttt{verify\_gray.py [NMAX]} of the same record checks the Gray-code construction of \cite[Section~7]{Genkin1}, which is not used here. The seeds were found by the randomised programs \texttt{find\_base.py} and \texttt{find\_intervals.py}, which use \texttt{dice\_lib.py} and write \texttt{base\_certificates.json} and \texttt{base\_intervals.json}.

\subsection*{Data for small \texorpdfstring{$n$}{n}}
In Table~\ref{tab:stats}, arcs were counted directly, and cycles of length $k\le5$ were counted as $\operatorname{tr}(A^k)/k$ for the adjacency matrix $A$; for $k\le5$ every closed walk of length $k$ is a cycle, because $G_n$ has no loops and no cycles of length $2$. The program \texttt{small\_n\_data.py [parts]} of~\cite{Genkin1}, which needs NumPy and SciPy, recomputes the rows $6\le n\le 9$ of Table~\ref{tab:stats} (parts \texttt{small} and \texttt{n9}; the latter takes a few minutes), the facts on $G_7$ in Remark~\ref{rem:G7} (part \texttt{g7}) and the two finite computations in the proof of Theorem~\ref{thm:few} (part \texttt{few}, which reports that $G_n^{(5)}$ has a cycle for $n=7$ and $9\le n\le25$ but not for $n=5,6,8$, and that $G_n^{(4)}$ is acyclic for $3\le n\le25$). The rows $n=10$ and $n=11$ come from the computations for Theorem~\ref{thm:exact}, and \texttt{verify\_circ.py} recounts the arcs. The row $n=12$ is from~\cite{Genkin3}, where the number of arcs is counted by several independent programs and proved in Lean~4, and the strong components are computed by a separate program. An earlier search with the CP-SAT solver of OR-Tools~\cite{cpsat} had already found a cycle of length $797$ in $G_7$ (\texttt{python circumference.py 7 1500}; the cycle is in \texttt{circumference\_G7.json}).

\subsection*{Theorem~\ref{thm:few}}
The program \texttt{few\_values\_check.py}, supplementary material of this article, checks Section~\ref{sec:few} with exact integer arithmetic, using only the Python standard library: the cycles of Table~\ref{tab:few} for $n=7$ and $9\le n\le2000$, the two cycles with $6$ values and the two compact certificates in the proof of Theorem~\ref{thm:few}, the sizes and the acyclicity of $G_6^{(5)}$ and $G_8^{(5)}$, and, as a sanity check, Lemma~\ref{lem:four} for $n\le20$. It runs in a few seconds and ends with \texttt{ALL SECTION 8 CHECKS PASSED}.

\subsection*{Remark~\ref{rem:pancyc}}
The program \texttt{pancyclic\_check.py}, also supplementary material of this article, needs NumPy. It reads the nine certificates named in Remark~\ref{rem:pancyc}, which are supplementary files of~\cite{Genkin2,Genkin3}; they can be given on the command line, and otherwise the program uses those of them that are in the working folder. For each certificate it checks that the listed dice are valid and pairwise distinct and that each of the $L$ arcs of the cycle has the required number of winning pairs of faces, counted pair by pair. It then looks for a chord of every span $s$ with $2\le s\le L-2$, first at random positions with a fixed seed and then, for the spans that are left, at all positions; in our run all chords were found at random positions. Every chord found is checked again by comparing all $n^2$ pairs of faces. A complete run covers the nine cases $G_7,\dots,G_{12}$, $H_6$, $H_8$ and $H_{10}$ and ends with \texttt{ALL PANCYCLICITY CHECKS PASSED (9 OF 9 CASES)}; if certificates are missing, the program names the cases that were not checked. It takes one to two minutes, most of it for $G_{12}$, and less than $1$\,GB of memory. With the option \texttt{--witnesses DIR} it also writes the chords to files.

\subsection*{Cycle packings}
The arcs of $G_n$ and $H_a$ were generated by computing all values $w(X,Y)$ as one matrix product: with $q(X)\in\Z^n$ the vector of face multiplicities and $b(X)_u=\#\{x\in X:x>u\}$, we have $w(X,Y)=b(X)\cdot q(Y)$. Strong components were computed with SciPy. The maximum cycle packings were computed with the assignment solver of OR-Tools~\cite{ortools} (arc cost $0$, fixed point cost $1$, with random tie-breaking). This took less than one second for $n\le8$, $11$\,s for $n=9$, and about $3$ minutes for $n=10$ and for $H_{10}$. The dual vectors were obtained by a Bellman--Ford computation in the residual graph and extended to all dice as in Section~\ref{sec:exact}. Patching, and the search for flags and for prime lengths (shortcuts $x\to\pi^2(x)$ that remove one vertex at a time), took at most about a minute. The search programs of~\cite{Genkin2}, which also need SciPy, Numba and OR-Tools, are \texttt{maxcover.py n seed [W]} (maximum cycle packing, dual, patching, flag and prime length), \texttt{certify.py file.json} (extension of the dual to all dice), \texttt{colgen.py n [W] [seed] [R]} (column generation, used for $n=11$) and \texttt{sparse\_cover.py a W K P} (the sparsified variant used for $H_{12}$), with the helpers \texttt{cover.py}, \texttt{tourls.py} and \texttt{dice\_lib.py}; here \texttt{W} is the required number of winning pairs.

For $n=11$ we used column generation. Initially, for every die we tested up to $3000$ random partners in each direction and kept up to $32$ out-arcs and $32$ in-arcs, about $2\cdot10^7$ arcs in total. Each round has three steps:
\begin{enumerate}
\item solve the assignment problem on all $352\,716$ dice with the current arcs;
\item compute an optimal dual $(u,v)$ by Bellman--Ford;
\item compute $w(X,Y)$ for all $352\,716^2$ ordered pairs, and add up to $256$ arcs $X\to Y$ per die violating $u(X)+v(Y)\le0$.
\end{enumerate}
After $10$ rounds (one hour in total) the packing number of the current arc set had risen from $308\,118$ to $319\,115$, and the last scan found no violated arc. So the final dual satisfies the hypotheses of Lemma~\ref{lem:dual} for every arc of $G_{11}$, and it is a certificate for the whole graph. The optimal packing had $18$ cycles, and patching with exact arc tests merged them into one cycle of length $319\,115$. The same procedure reproduces $\nu(G_8)$ and $\nu(G_9)$.

For $H_{12}$ the arc set (about $2.9\cdot10^{10}$ arcs) is too large to store. Instead, for every die we tested up to $3000$ random partners in each direction and kept the first $32$ out-arcs and the first $32$ in-arcs found. For the $3\%$ of dice with fewer than $4$ hits we scanned all partners exactly and kept up to $32$ arcs by reservoir sampling. This gave a subgraph with $7.8\cdot10^7$ arcs. We then worked in the largest strong component of this subgraph, which has $1\,326\,232$ dice. Its maximum cycle packing, computed by the same solver in $22$ minutes, covers $1\,261\,193$ dice in $14$ cycles. Patching with exact arc tests merged them into one cycle, and $16$ shortcuts gave the flagged cycle of prime length $1\,261\,177$. Every arc of the final cycle and flag is checked exactly (\texttt{verify\_flagged.py}), so the result is a valid lower bound; Table~\ref{tab:H} lists only this certified value. On $H_8$ and $H_{10}$ the same sparsified procedure loses only about $1\%$ and $2\%$ against the exact optimum.

\subsection*{The flagged cycle in \texorpdfstring{$H_{14}$}{H14}}
The graph $H_{14}$ has $\binom{27}{14}=20\,058\,300$ vertices, too many for cycle packings. The flagged cycle of Proposition~\ref{prop:H} was found by a randomised local search that maintains a single cycle and enlarges it step by step. The flag $(x_0,d_1,d_2)$ is fixed at the start: $d_1$ and $d_2$ are never inserted into the cycle, and $x_0$ is never removed from it. Arcs are tested with the bilinear form $w(X,Y)=b(X)\cdot q(Y)$ in single-precision matrix products, which are exact because all values are integers below $2^{24}$, and every arc that is used is checked again in integer arithmetic. The dice are sorted by face sum, with ties broken at random, and candidate moves are mainly sought in windows of nearby positions in this order, since arcs of the neutral graphs tend to join dice of similar face sums. A die $v$ off the cycle is inserted between consecutive cycle dice $b\to c$ when $b\to v\to c$; later passes also let $v$ replace a cycle die, which is then re-inserted elsewhere, or let $v$ take the place of a segment of the cycle that is re-inserted between two other consecutive cycle dice. These moves reached a cycle of length $19\,195\,976$, and $13$ shortcuts $q_{i-1}\to q_{i+1}$ that keep $x_0$ then gave the prime length $19\,195\,963$. The search took about $14$ processor-hours and less than $2$\,GB of memory per process. It is randomised and partly limited by time budgets, so a new run gives a different cycle; only the final cycle matters for the proof, and the search programs are not among the supplementary files.

The certificate \texttt{cert\_H14\_h19195963.txt.gz} ($92.5$\,MB) is a gzip-compressed text file. Its first line is \texttt{a=14 h=19195963 flag=triangle}. Lines $2,\dots,h+1$ hold $q_0,\dots,q_{h-1}$ in cyclic order, with $q_0=x_0$, and lines $h+2$ and $h+3$ hold $d_1$ and $d_2$. Each die is written as $14$ nondecreasing lower-case hexadecimal digits (\texttt{1}--\texttt{9} and \texttt{a}--\texttt{e} for the faces $1$--$14$). The certificate proves the statement on $H_{14}$ in Proposition~\ref{prop:H} if its $h+2$ dice are pairwise distinct, if $w(q_k,q_{k+1})=98$ for $0\le k\le h-2$ and $w(q_{h-1},q_0)=98$, if $w(q_0,d_1)=w(d_1,d_2)=w(d_2,q_0)=98$, and if $h$ is prime. The two checkers \texttt{verify\_H14.py} and \texttt{check\_H14.py} were written separately. Both count the $196$ pairs of faces of every arc directly, and both check the primality of $h$ and the inequality $(h-1)^6>1261176^7$, which says that $\frac1{14}\log_2(h-1)>\frac1{12}\log_2 1261176$. They need Python~3 and NumPy and take about ten seconds and $1$\,GB of memory; \texttt{check\_H14.py --pure} needs only the standard library. We also checked that both programs reject corrupted copies of the certificate in which any one of the conditions fails.

\subsection*{Verification of Theorem~\ref{thm:exact} and Proposition~\ref{prop:H}}
The record~\cite{Genkin2} contains the gzipped certificates for $G_7,\dots,G_{11}$ and for $H_6,H_8,H_{10}$ (between $1.8$\,kB and $2.4$\,MB each), the flagged cycle in $H_{12}$ ($5$\,MB), and the independent verifiers \texttt{verify\_circ.py} and \texttt{verify\_flagged.py}. The verifiers are short (under $120$ lines each) and use only NumPy, and \texttt{verify\_circ.py} enumerates every arc again. The commands are
\begin{quote}
\texttt{python verify\_circ.py cert\_G7.json.gz cert\_G8.json.gz}\\
\hspace*{2em}\texttt{cert\_G9.json.gz cert\_G10.json.gz cert\_G11.json.gz}\\
\hspace*{2em}\texttt{cert\_G6\_w18.json.gz cert\_G8\_w32.json.gz}\\
\hspace*{2em}\texttt{cert\_G10\_w50.json.gz}\\
\texttt{python verify\_flagged.py flagged\_H12.json.gz}\\
\texttt{python verify\_H14.py cert\_H14\_h19195963.txt.gz}\\
\texttt{python check\_H14.py cert\_H14\_h19195963.txt.gz}\\
\texttt{python product.py 13}
\end{quote}
The last command performs the explicit check of the phase-shifted product described at the end of Section~\ref{sec:growth}. For $n\le9$, \texttt{verify\_circ.py} takes seconds, and for $n=10$ a few minutes per certificate. For $n=11$ it examines all $352\,716^2$ ordered pairs of dice and checks the dual on each of the $2\,075\,432\,216$ arcs. It uses floating-point matrix products, which are exact here because all values are integers below $2^{53}$, and it runs in under half an hour. The certificate for $G_{12}$ ($5.9$\,MB) and its two checkers, \texttt{check.py} and \texttt{check\_independent.py}, are supplementary files of~\cite{Genkin3}; they take about an hour and about two minutes, respectively \cite[Section~5]{Genkin3}.

\section{Open problems and conjectures}\label{sec:open}

We restate the problems and conjectures of the first version of this paper, which go back to~\cite{Genkin1,Genkin2}; its Problem~11.4 is now stated as Conjecture~\ref{conj:pancyc}. We add notes on their status and then summarise in date order the work on them by others that we know of. None of this work has been refereed, and we report its results as claims of their authors, except for the cases $7\le n\le12$ of Conjecture~\ref{conj:pancyc}, which Remark~\ref{rem:pancyc} confirms.

\begin{problem}[solution reported in~\cite{Uyar1,Uyar2}]\label{prob:lim}
Does $\lim_{n\to\infty}\frac1n\log_2c(n)$ exist? By Corollary~\ref{cor:rate} and the trivial bound $c(n)<4^n$ it lies between $1.728$ and $2$ if it exists. Is there even a constant $\beta>0$ with $c(n)\ge\beta\binom{2n-1}{n}$ for all large $n$? Is $\nu(G_n)/\binom{2n-1}{n}\to1$?
\end{problem}

These questions go back to~\cite[Problem~9.1]{Genkin1} and~\cite[Question~7.3]{Genkin2}. Uyar's preprints~\cite{Uyar1,Uyar2} report positive answers to all three of them (see below).

The largest strong component contains $63.0\%$, $67.1\%$, $84.1\%$ and $88.5\%$ of all dice for $n=7,8,9,10$, and $95.4\%$ for $n=12$~\cite{Genkin3}. In every case where we computed an optimal cycle packing ($G_n$ for $7\le n\le12$ and $H_a$ for $a=6,8,10$), some optimal cycle packing could be patched into a single cycle. We expect this to continue.

\begin{conjecture}\label{conj:nu}
For every $n\ge7$, $c(n)=\nu(G_n)$.
\end{conjecture}

This was~\cite[Conjecture~7.1]{Genkin2}. By Theorem~\ref{thm:exact} the conjecture holds for $7\le n\le12$, where the case $n=12$ is the main result of~\cite{Genkin3}. For $n=13$ it is reported in~\cite{LN}, with $c(13)=\nu(G_{13})=4\,969\,949$; we know of no determination of $c(14)$ or $\nu(G_{14})$.

The proportion of dice on a longest cycle increases with $n$ in Table~\ref{tab:G}, and the same holds for the neutral graphs (Table~\ref{tab:H}). This suggests a strong positive answer to the second question of Problem~\ref{prob:lim}.

\begin{conjecture}[proof claimed in~\cite{Uyar2}]\label{conj:ratio}
$c(n)/\binom{2n-1}{n}\to1$ as $n\to\infty$. In particular $\lim_{n\to\infty}\frac1n\log_2c(n)=2$.
\end{conjecture}

This was~\cite[Conjecture~7.2]{Genkin2}. By Theorem~\ref{thm:growth}, the second statement of Conjecture~\ref{conj:ratio} would already follow from a much weaker property of the neutral graphs: for every $\eps>0$ there should be an even $a$ such that $H_a$ has a flagged cycle of prime length at least $4^{(1-\eps)a}$. The reason is that $\liminf_n\frac1n\log_2c(n)\ge\sup_a\frac1a\log_2(h_a-1)$, where $h_a$ is the largest prime $h\ge5$ such that $H_a$ has a flagged cycle of length $h$, and the supremum is over the even $a$ for which such a prime exists. Within the approach of this paper, the difficulty in proving that the limit exists is to multiply two \emph{long} cycles whose lengths may share large factors. Eucaristo~\cite{Eucaristo1} claims that $H_a$ has flagged cycles of prime length $4^{(1-o(1))a}$ for all large even $a$ (see below).

\begin{conjecture}\label{conj:pancyc}
For every $n\ge7$ the graph $G_n$ is weakly pancyclic, that is, it contains a cycle of every length from $3$ to $c(n)$.
\end{conjecture}

This was posed as a question in~\cite[Problem~9.3]{Genkin1} and as Problem~11.4 in the first version of this paper. It holds for $7\le n\le12$: this was first shown in~\cite{LN}, and Remark~\ref{rem:pancyc} gives a different certificate. It is reported for $n=13$ in~\cite{LN}, and it is claimed for every $n\ge10^{20}$ in two drafts in~\cite{LN}. We know of no result on the remaining range $14\le n<10^{20}$ beyond lower bounds on the lengths of initial intervals of cycle lengths.

\subsection*{Recent work}
Write $V_n=\binom{2n-1}{n}$, and let $I(n)$ be the largest integer $M$ such that $G_n$ contains a cycle of every length from $3$ to $M$, so that $I(n)\le c(n)\le\nu(G_n)\le V_n$. In date order, we know of the following work; none of it has been refereed. For the repositories we give the times of the commits cited.
\begin{itemize}
\item \emph{15 December 2026.} In two preprints, Uyar reports proofs formalised in Lean~4; both preprints state that independent human peer review is pending. For every $\eps>0$ and all sufficiently large $n$, the graph $G_n$ contains a cycle of every length from $3$ to $2^{(2-\eps)n}$, so that $\frac1n\log_2I(n)\to2$ and $\frac1n\log_2c(n)\to2$~\cite[Theorem~1]{Uyar1}; for instance, every length from $3$ to $2^n$ occurs once $n\ge144\,000$. Moreover, $c(n)\ge\bigl(1-\exp(-\sqrt n/(2\cdot10^8))\bigr)V_n$ for $n\ge10^{60}$~\cite[Theorem~1]{Uyar2}, so that $c(n)/V_n\to1$ and $\nu(G_n)/V_n\to1$. If correct, these results answer the three questions of Problem~\ref{prob:lim} and prove Conjecture~\ref{conj:ratio}; they leave Conjecture~\ref{conj:nu} open~\cite[Section~1]{Uyar2}.
\item \emph{26 December 2026, 08:09 UTC.} In a note in a public repository, Eucaristo~\cite{Eucaristo1} claims that $\log_2I(n)\ge2n-O(n^{2/3}\log n)$, and that for all sufficiently large even $a$ the neutral graph $H_a$ contains a flagged cycle of prime length $h$ with $\log_2h\ge2a-O(a^{2/3}\log a)$, the property described after Conjecture~\ref{conj:ratio}. Lean checks some of its lemmas; the rest of the argument is a written proof.
\item \emph{26 December 2026, 10:51 UTC.} In a public repository, littlenoob-cccp~\cite{LN} shows from our certified cycles that $G_n$ is weakly pancyclic for $7\le n\le12$ (Remark~\ref{rem:pancyc}). The repository also reports a cycle of length $4\,969\,949$ in $G_{13}$, a certificate that no family of disjoint cycles in $G_{13}$ covers more dice, and cycles of all shorter lengths, so that $I(13)=c(13)=\nu(G_{13})=4\,969\,949$. It gives explicit lower bounds on $I(n)$ for larger $n$. In two drafts that build on~\cite{Uyar1,Uyar2} and are marked as neither refereed nor formally verified, it claims that $I(n)\ge\lfloor(1-n^{-41})V_n\rfloor$, and in fact $I(n)=c(n)$, for every $n\ge10^{20}$.
\item \emph{26 December 2026, 16:47 UTC.} In a second note, Eucaristo~\cite{Eucaristo2} claims that for every fixed $A>0$ and all sufficiently large $n$ the graph $G_n$ contains a cycle of every length from $3$ to $\lfloor(1-n^{-A})V_n\rfloor$, so that $I(n)/V_n\to1$; the note says that this proves Conjecture~\ref{conj:ratio} if its argument is correct. Again Lean checks some of the lemmas, and the rest of the argument is a written proof.
\end{itemize}

\appendix
\section{The gadget}\label{app:gadgets}

Dice are written as strings of face values. The cycles $F$, $Q_4$, $Q_5$ and $P$ are listed starting from $e_0$.

\medskip
\noindent\textbf{Gadget of length 61 in $G_{7}$}, with $e_0=\mathtt{1333556}$:\\
{\footnotesize\ttfamily
F\ \ = 1333556 2222577 1136666\\
Q4\ = 1333556 2224457 1115556 2444445\\
Q5\ = 1333556 1133345 2222267 1115667 3444555\\
P\ \ = (read row by row)\\
\hspace*{2em}1333556 1233335 2222267 1113477 2222236 1114555 1123444 1133333\\
\hspace*{2em}1222257 1114446 1133334 2222277 1114577 2223345 1113367 2222226\\
\hspace*{2em}1113555 2222444 1233333 2222256 1114556 2233444 2222247 1115666\\
\hspace*{2em}1123555 1144444 2233345 2222255 1114457 3333336 2223455 1133345\\
\hspace*{2em}1222256 1114445 1333334 2222347 1115556 2223445 1133344 2222266\\
\hspace*{2em}1114566 1133444 1222267 1114456 2333335 1222567 1133355 2222257\\
\hspace*{2em}1114667 2233555 1124455 1333335 2222455 1124444 1233337 1122555\\
\hspace*{2em}1134444 2333336 2222467 1135555 2344447\\
}\medskip

\section*{Acknowledgment}
This work was developed with the assistance of Anthropic's Claude Opus~5.5. The author takes full responsibility for the content of this work.

\section*{Declaration of competing interest}
The author declares that he has no known competing financial interests or personal relationships that could have appeared to influence the work reported in this paper.

\section*{Funding}
This research did not receive any specific grant from funding agencies in the public, commercial, or not-for-profit sectors.

\section*{Data availability}
The programs that check Section~\ref{sec:few} and Remark~\ref{rem:pancyc} are supplementary material of this article. All other certificates for the computer-assisted proofs in this paper, and the programs used to find and verify them and to carry out the other computations reported here, are openly available at Zenodo as the supplementary files of the preprints \zdoi{24399249} and \zdoi{24413311} and, for $n=12$, of the note \zdoi{24921918}, except for the flagged cycle in $H_{14}$: its certificate and its two checkers, but not the search programs, are files of version~2 of the second preprint, \zdoi{24588418}.

{\raggedright

\par}

\end{document}